\documentclass[11pt]{amsart}
\usepackage{amsmath,amssymb,amsthm}
\usepackage[margin=1.15in]{geometry}
\usepackage[colorlinks=true,linkcolor=blue,citecolor=blue]{hyperref}

\newtheorem{theorem}{Theorem}
\newtheorem{lemma}[theorem]{Lemma}
\newtheorem{corollary}[theorem]{Corollary}
\theoremstyle{definition}
\newtheorem{definition}[theorem]{Definition}
\theoremstyle{remark}
\newtheorem*{remark}{Remark}

\newcommand{\cP}{\mathcal{P}}
\newcommand{\Mt}{\widetilde{M}}
\newcommand{\poch}{(\,\cdot\,)}
\newcommand{\Nhat}{\widehat{N}}

\title{Algebra of unordered multipartitions}
\author{Robert Schneider}

\address{Department of Mathematical Sciences\newline
Michigan Technological University\newline
Houghton, Michigan 49931, U.S.A.}
\email{robertsc@mtu.edu}

\dedicatory{Dedicated to George E. Andrews on his birthday}

\begin{document}
\emergencystretch=1.5em

\begin{abstract}
Define an unordered multipartition as a multiset whose elements are integer partitions. We combine ideas from abstract algebra with the author's previous work on a multiplicative theory of partitions to establish a purely partition-theoretic algebra of integer partitions -- a theory working directly with partitions and multipartitions before taking numerical specializations, in harmony with the conventions of abstract algebra as well as the techniques of partition theory. As examples of applications, we give an algebraic proof of Glaisher's theorem, and we prove the Ramanujan congruences from a property of $t$-cores.
\end{abstract}

\maketitle

\section{Usual arithmetic holds for partitions}

This paper follows up on the author's study \cite{Sch-over}, which extends the partition multiplication of \cite{Sch-qbracket, Sch-thesis} to overpartitions and proves that they form an Abelian group, isomorphic to the positive rationals. Here we take formal sums of partitions and study the ring they form.\footnote{The research program this paper exemplifies, an algebra of partitions without appealing to generating functions or the arithmetic of integers, was first initiated by the author and Ian Wagner during conversations as Ph.D. students at Emory University, and also is inspired by the author's conversations with his collaborator, Andrew V. Sills. Some of these ideas were sketched in Appendix~B of \cite{Sch-thesis} and in an early draft of this paper \cite{Sch-notes}. Building on \cite{Sch-thesis, Sch-notes}, Dawsey, du Preez and Van Surksum \cite{DPV} make a related study of groups, vector spaces and rings whose elements are partitions; Keith studies unordered multipartitions from a $q$-series standpoint  \cite{Keith_preprint}.}

Recall that a multiset is a generalization of a set (finite or infinite) whose different elements are permitted finitely many repetitions. Let $\mathbb N := \{1, 2, 3, 4, \dots\}$ denote the positive integers. Let $\cP$ denote the set of integer partitions, i.e., all finite multisets of  $\mathbb{N}$, and let $\lambda = (\lambda_1, \lambda_2, \dots, \lambda_r)$ denote a generic partition with integer parts $\lambda_1 \geq \lambda_2 \geq \dots \geq \lambda_r \geq 1$, and with $\emptyset$ the empty partition. Let $|\lambda|$ denote the size of partition $\lambda$ (sum of  parts), let $\ell(\lambda)$ denote the partition length (number of parts), and let $N(\lambda)$ denote the partition norm (product of parts), with $|\emptyset|=\ell(\emptyset)=0, N(\emptyset)=1$.  

We recall partition multiplication  (multiset union of the parts) and partition division (deleting a ``subpartition'' of parts) as defined in \cite{Sch-qbracket, Sch-thesis};  for $\delta,\lambda\in\mathcal P$, we write  $\delta|\lambda$  if the parts of the subpartition  $\delta$ are all parts of  $\lambda$ with multiplicity and write $\lambda/\delta$ for the partition that results from deleting the parts of $\delta$ from $\lambda$. Furthermore, we recall the multiplicative theory of partition analogs of classical arithmetic functions, Cauchy products, zeta functions, etc.\ developed in \cite{ORS, OSW, Sch-zeta, Sch-qbracket, Sch-thesis, SS-zeta} and other works, which fits naturally into the theoretical framework sketched here (see the Remark after Theorem~\ref{thm:P}).

Let $M(S)$ denote the set of all multisets with elements from some countable set $S$. In particular, if $S$ is the set $\cP$ then $A \in M(\cP)$ means
\[
A = \{\alpha, \beta, \gamma, \dots\}, \qquad \alpha, \beta, \gamma, \dots \in \cP,
\]
with partitions $\alpha, \beta, \gamma, \dots$, not necessarily distinct. We will call such a multiset $A$ an {unordered multipartition} (or simply multipartition when the context is clear), and call it {finite} if there are $k < \infty$ components $\alpha, \beta, \gamma$, etc. Throughout this paper, set braces denote multisets; partitions use parentheses as they are notated above. We define $O$ to be the {empty multipartition}, noting $O \neq \emptyset$ (the empty partition is a nonempty multipartition in this setting). 

Ordered multipartitions with $k$ components are   visualized as $k$-colored partitions \cite{Andrews_chapter}. Differing from the usual multipartition conventions, for full formal generality we allow multipartitions to be unordered so they lose the colored interpretation, and either finite or infinite in cardinality. Then $\cP$ itself is a multipartition (an infinite one), as is any subset $\cP' \subseteq \cP$. 

For notational ease, we will identify a multipartition consisting of a single partition with the partition itself:
\[
\{\lambda\} = \lambda.
\]
Let us define an addition ``$+$'' between multipartitions by their multiset union, viz.
\[
\{\alpha, \beta\} + \{\gamma\} := \{\alpha, \beta, \gamma\},
\]
and allow this operation (and most of the following algebraic considerations) to extend to multisets in general. Thus addition is commutative and associative, and $A + O = A$ for all $A \in M(\cP)$ ($O$ is the additive identity). We note by our convention $\{\lambda\} = \lambda$ that the ``$+$'' operation then extends formally to partitions, e.g.
\[
\lambda + \gamma := \{\lambda\} + \{\gamma\} = \{\lambda, \gamma\}.
\]
So we may feel justified in writing, for example,
\[
\lambda + O = \lambda, \qquad \lambda + \lambda = 2\lambda, \qquad \sum_{\lambda \in A} \lambda = A,
\]
keeping in mind the sums denote multipartitions (not numbers). As no partition is repeated infinitely often in a multiset, the sum on the right always strictly represents a multiset, and the products below are defined in the same sense, coefficient by coefficient. In any event, partitions enjoy something like the usual arithmetic.

Moreover, we use the usual multipartition valuation for finite $A \in M(\cP)$:
\[
|A| = \Big|\sum_{\lambda \in A} \lambda\Big| := \sum_{\lambda \in A} |\lambda| \in \mathbb{Z}_{\geq 0},
\]
where $|\lambda|$ is the size (sum of parts) of the partition.

Let us define a negative multipartition $-A$ as the additive inverse of $A \in M(\cP)$:
\[
A - A := A + (-A) = O.
\]
Then it also makes sense to write down a ``negative partition'', viz.\ $-\lambda := -\{\lambda\}$; products of negative partitions then follow from distributivity below, e.g.\ $(-\emptyset)(-\emptyset) = \emptyset$. For $A, B \in M(\cP)$, we may also admit the formal difference $A - B$ as a multipartition with ``negatives''.

We define multiplication of multipartitions as in the construction of monoid rings:
\[
\{\alpha, \beta\}\{\lambda, \gamma\} := \{\alpha\lambda, \alpha\gamma, \beta\lambda, \beta\gamma\},
\]
where the right-hand elements represent products of partitions as in \cite{Sch-qbracket, Sch-thesis}, with $\emptyset = \{\emptyset\}$ being the identity, and setting $O \cdot A := O$ for any $A \in M(\cP)$. Multiset brackets behave well under this product, in terms of partition multiplication:
\[
\{\lambda\}\{\gamma\} = \{\lambda\gamma\} = \lambda\gamma.
\]
The product is defined for infinite multipartitions as well, since a partition $\nu$ has only finitely many factorizations $\nu = \alpha\lambda$, one for each subpartition $\alpha$ of $\nu$.

We define the reciprocal multipartition $A^{-1}$ of $A$ formally, in a field of fractions, so that every nonzero multipartition has a multiplicative inverse, e.g.\ $AA^{-1} = \emptyset$ if $A \neq O$ (this is justified below, as multipartitions have no zero divisors), which we can extend to ``reciprocal partitions'', viz.\ $\lambda^{-1} := \{\lambda\}^{-1}$, and to ``formal partitions'' $\gamma\lambda^{-1}$ for $\gamma, \lambda \in \cP$. Formal partitions are interpreted as overpartitions in \cite{Sch-over}, where a part with negative multiplicity is read as an overlined part: the reciprocal partition $\lambda^{-1}$ is the overpartition with the parts of $\lambda$ in which every part size is overlined, and the formal partition $\gamma\lambda^{-1}$ is the overpartition with rational form $\gamma/\lambda$ in the sense of \cite{Sch-over}, after common parts cancel.\footnote{The author credits Philip Cuthbertson and Hunter Waldron for noting   the overpartition interpretation \cite{Sch-over}.} For consistency, we will take size $|\lambda^{-1}| := -|\lambda|$, length $\ell(\lambda^{-1}) := -\ell(\lambda)$, and norm $N(\lambda^{-1}) := 1/N(\lambda)$.\footnote{The oversize, overlength and overnorm of \cite{Sch-over}.} If $\lambda$ is a subpartition of partition $\gamma$ then we identify the product $\gamma\lambda^{-1} = \lambda^{-1}\gamma = \{\lambda\}^{-1}\{\gamma\}$ with the partition $\gamma/\lambda$ formed by deleting the parts of $\lambda$ from $\gamma$. We may admit $AB^{-1}$ as a ``formal multipartition'' for $A, B \in M(\cP)$, $B \neq O$.

Clearly this multipartition product induces a semiring theory in the set $M(\cP)$ and a ring theory if we admit negative multipartitions, as the product is defined to yield distributivity: 
\[
\lambda(\alpha + \beta) = \{\lambda\}\{\alpha, \beta\} = \{\alpha\lambda, \beta\lambda\} = \alpha\lambda + \beta\lambda.
\]
Concretely, write $x_n$ for the partition $(n)$ of length one, so that a partition with $m_n$ parts equal to $n$ becomes the monomial $x_1^{m_1} x_2^{m_2} x_3^{m_3} \cdots$. Finite multipartitions with negatives then form the polynomial ring $R := \mathbb{Z}[x_1, x_2, x_3, \dots]$, and all multipartitions with negatives form the power series ring $\mathbb{Z}[[x_1, x_2, x_3, \dots]]$ of all formal sums of monomials (the completion with respect to partition size, with $\deg x_n = n$), which has no zero divisors: the terms of least size in two nonzero multipartitions are nonzero polynomials, and their product gives the terms of least size in the product.
Among finite multipartitions only $\pm\emptyset$ are invertible; in the power series ring, exactly those with coefficient $\pm 1$ on $\emptyset$ are, such as $\emptyset - (n)$ in Theorem~\ref{thm:P} below. So if we denote by $\Mt = \Mt(\cP)$ the set of formal multipartitions $AB^{-1}$, with $A$ and $B$ multipartitions (negatives admitted) and $B \neq O$, then $\Mt$ is a field: the field of fractions of this ring.

\section{Functions on partitions extend to multipartitions}

Consider now a function $f : \cP \to T$ defined on partitions, with a target set $T$ in which we shall assume addition, multiplication, and inverse operations make sense, when needed. As we did with $|A|$ above, we wish to extend all functions on partitions to functions $f : M(\cP) \to M(T)$ on multipartitions (as well as ``formal multipartitions'' $\Mt(\cP)$) by applying them to each constituent partition:
\[
f(A) = f(\{\alpha, \beta, \gamma, \dots\}) := \{f(\alpha), f(\beta), f(\gamma), \dots\} \in M(T),
\]
or in summation form,
\[
f\Big(\sum_{\lambda \in A} \lambda\Big) = \sum_{\lambda \in A} f(\lambda),
\]
which (unless $T \subseteq M(\cP)$) now represents a multiset of elements from $T$ on the right-hand side (or perhaps a sum in $T$ if addition is defined there) instead of a multipartition. We will use both readings: the multiset of values, and, where addition is defined in $T$ and the sum converges, the sum in $T$, which extends $f$ linearly with $f(-A) = -f(A)$.

If, furthermore, the function $f : \cP \to T$ is completely multiplicative, i.e., $f(\lambda\gamma) = f(\lambda)f(\gamma)$ with $f(\emptyset)$ mapped to the multiplicative identity in $T$, a quick calculation shows that $f$ is also multiplicative as a function on $M(\cP)$, e.g.\ for $A, B \in M(\cP)$ we have
\[
f(AB) = f(A)f(B).
\]
Read as a sum in $T$, then $f$ is a ring homomorphism on finite multipartitions (and on infinite ones when the sums converge); the norm $N$,   supernorm $\Nhat$  \cite{DJS, Lag}, and   mapping $\lambda \mapsto q^{|\lambda|}$ are   examples of multiplicative $f$. We    assume these notational extensions when  they are well-defined;
on formal multipartitions we define $f(AB^{-1}) := f(A)f(B)^{-1}$ when $f(B)$ is invertible. 

\begin{remark} Additive statistics such as size and length are not multiplicative; extended linearly they obey a product rule instead, $|AB| = c(B)\,|A| + c(A)\,|B|$, where $c(A)$ (resp. $c(B)$) is the number of components of $A$ (resp. of $B$), counted with $\pm$ signs.\end{remark}

These formal ideas are in harmony with the theory of product-sum generating functions. For $(n) \in \cP$ a partition of length one, $n \geq 1$, let us define a multipartition that captures the essence of Eulerian partition generating functions.

\begin{definition}
We define an ``empty'' Pochhammer symbol as follows:
\[
\poch_\infty := \{\emptyset, -(1)\}\{\emptyset, -(2)\}\{\emptyset, -(3)\} \cdots = \prod_{n=1}^{\infty} \big(\emptyset - (n)\big).
\]
(The product is defined coefficient by coefficient, since each partition involves only finitely many of the factors.)
\end{definition}

\begin{theorem}\label{thm:P}
The reciprocal of this ``empty'' Pochhammer symbol is the set of partitions:
\[
\poch_\infty^{-1} = \cP.
\]
\end{theorem}

\begin{proof}
We can extend geometric series to this multipartition setting since $(\emptyset - (n))(\emptyset + (n) + (n)^2 + \cdots) = \emptyset$, and further extend the action of partition functions to formal multipartitions, then by the notations above and standard ideas about generating functions we write
\begin{align*}
\poch_\infty^{-1} &= \prod_{n=1}^{\infty} \big(\emptyset - (n)\big)^{-1} = \prod_{n=1}^{\infty} \big(\emptyset + (n) + (n)^2 + (n)^3 + \cdots\big)\\
&= \sum_{\lambda \in \cP} \prod_{n=1}^{\infty} (n)^{m_n(\lambda)} = \sum_{\lambda \in \cP} \lambda = \cP,
\end{align*}
where $m_n(\lambda) \geq 0$ denotes the multiplicity (i.e., frequency) of $n$ as a part of $\lambda$.
\end{proof}

\begin{remark}
Theorem~\ref{thm:P} is the multipartition form of the partition M\"obius identity of \cite{Sch-qbracket}. Expanding the product gives $\poch_\infty = \sum_{\lambda \in \cP} \mu_\cP(\lambda)\,\lambda$, where $\mu_\cP(\lambda) = (-1)^{\ell(\lambda)}$ if $\lambda$ has distinct parts and $\mu_\cP(\lambda) = 0$ otherwise \cite[Def.~3.1]{Sch-qbracket}; so $\poch_\infty \cdot \cP = \emptyset$ says that $\mu_\cP$ summed over the subpartitions of any $\lambda \neq \emptyset$ is $0$ \cite[Prop.~3.2]{Sch-qbracket}.

More generally, to $f : \cP \to \mathbb{C}$ attach its generating multipartition $F_f := \sum_{\lambda \in \cP} f(\lambda)\,\lambda$, with coefficients in $\mathbb C$. Then $F_f F_g$ is the generating multipartition of the subpartition convolution $(f * g)(\lambda) := \sum_{\delta \mid \lambda} f(\delta)\,g(\lambda/\delta)$; so a divisor sum is multiplication by $\cP$, and M\"obius inversion \cite[Prop.~3.3]{Sch-qbracket} is multiplication by $\poch_\infty$. For instance, the partition phi function $\varphi_\cP$ of \cite[Def.~3.5]{Sch-qbracket} summed over the subpartitions of $\lambda$ is $N(\lambda)$ \cite[Prop.~3.6]{Sch-qbracket}, i.e., $F_\varphi \cdot \cP = F_N$.

Finally, $\lambda \mapsto q^{|\lambda|}$ is completely multiplicative, so it is a ring homomorphism sending $\poch_\infty$ to $(q;q)_\infty$ and $\cP$ to $1/(q;q)_\infty$. It sends $F_f \cdot \poch_\infty$ to the $q$-bracket $\langle f \rangle_q$ of Bloch and Okounkov \cite{BO} (see also \cite{Zagier}), so Theorems~4.1 and~4.9 of \cite{Sch-qbracket} are images of Theorem~\ref{thm:P}; likewise $\langle f \rangle_q^{(n)}$ is the image of $F_f \cdot \poch_\infty^n$, and the $\star$ product of \cite[Appendix]{Sch-qbracket} satisfies $\langle f \rangle_q \star \langle g \rangle_q = \langle f * g \rangle_q$, with $*$ the subpartition convolution defined here.\footnote{For further developments in the direction of the $q$-bracket arithmetic of \cite[Appendix]{Sch-qbracket}, including a multivariate bracket and an induced product on functions on partitions, see \cite[\S 3]{vI} and \cite[\S 2]{BvI}.}
\end{remark}

Along similar lines, if $f : \cP \to T$ is completely multiplicative we have, when the sums converge in $T$,
\begin{align*}
f\big(\poch_\infty^{-1}\big) &= \prod_{n=1}^{\infty} f\big(\emptyset - (n)\big)^{-1} = \prod_{n=1}^{\infty} \big(f(\emptyset) - f((n))\big)^{-1}\\
&= \sum_{\lambda \in \cP} \prod_{n=1}^{\infty} f((n))^{m_n(\lambda)} = \sum_{\lambda \in \cP} f(\lambda) = f\Big(\sum_{\lambda \in \cP} \lambda\Big) = f(\cP).
\end{align*}

If $T \subseteq \mathbb{C}$ (and $f$ is not identically zero, so that $f(\emptyset) = 1$), we can define a convenient analytic object $f_{z,q} : \cP \to \mathbb{C}$ by
\[
f_{z,q}(\lambda) := f(\lambda)\, z^{\ell(\lambda)} q^{|\lambda|}
\]
for appropriate $z, q \in \mathbb{C}$ so as to ensure convergence, where $\ell(\lambda)$, $|\lambda|$ denote the length and size of $\lambda$, respectively, giving connections to classical $q$-series such as in the next identity.

\begin{theorem}\label{thm:I}
Let $I(\lambda) \equiv 1$ for all partitions $\lambda$; thus $I_{z,q}(\lambda) = z^{\ell(\lambda)} q^{|\lambda|}$. Then for $|q| < 1$ and $|z| < 1$:
\[
I_{z,q}(\cP) = (1 - z) \sum_{n=0}^{\infty} \frac{z^n}{(q;q)_n},
\]
where $(q;q)_n := \prod_{i=1}^{n} (1 - q^i)$ is the usual $q$-Pochhammer symbol.
\end{theorem}

\begin{proof}
From the preceding considerations, noting $I_{z,q}$ is completely multiplicative in the partition sense with $I_{z,q}((n)) = z^{\ell((n))} q^{|(n)|} = zq^n$, set $|zq| < 1$ for convergence to yield
\[
I_{z,q}(\cP) = I_{z,q}\big(\poch_\infty^{-1}\big) = \prod_{n=1}^{\infty} (1 - zq^n)^{-1},
\]
where the product is taken in $\mathbb{C}$, and apply the $q$-binomial theorem, which requires $|z| < 1$.
\end{proof}

For $|zq| < 1$, Euler's identity gives instead 
\[
I_{z,q}(\cP) = \sum_{n=0}^{\infty} \frac{z^n q^n}{(q;q)_n}.
\]
 
  If for $X \subseteq \mathbb{N}$ we more generally define
\[
\poch_X := \prod_{n \in X} \big(\emptyset - (n)\big),
\]
then if $\cP_X \subseteq \cP$ denotes partitions whose parts are elements of $X$, we also have that
\[
\poch_X^{-1} = \cP_X, \qquad f\big(\poch_X^{-1}\big) = f(\cP_X),
\]
for $f$ completely multiplicative in the partition sense. For example, recall the norm $N(\lambda) := \lambda_1 \lambda_2 \cdots \lambda_r$ of the partition, with $N(\emptyset) := 1$ \cite{SS-norm}, and $N^{-s}(\lambda) := 1/N(\lambda)^s$ for $s \in \mathbb{C}$. Then $N^{-s}(\cP_X)$ is the partition zeta function $\zeta_{\cP_X}(s)$ of \cite{Sch-zeta}, which converges for $\operatorname{Re}(s) > 1$ when $1 \notin X$. Let $\mathbb{P}$ denote the set of prime numbers.

\begin{theorem}
For $\operatorname{Re}(s) > 1$ we have that
\[
N^{-s}(\cP_{\mathbb{P}}) = \zeta(s).
\]
\end{theorem}

\begin{proof}
The proof proceeds much as with Theorem~\ref{thm:I}, noting $N^{-s}(\cP_{\mathbb{P}}) = N^{-s}\big(\poch_{\mathbb{P}}^{-1}\big)$.
\end{proof}

\section{Multiplicities represent logarithms}

We now turn our attention to structures within the set of multiplicities (i.e., frequencies) of the parts of partitions. Letting $m_i(\lambda) \geq 0$ denote the multiplicity of $i$ as a part of $\lambda \in \cP$ (or just $m_i$ if the partition $\lambda$ is clear), recall the usual ``part-multiplicity notation'':
\[
\lambda = (1^{m_1} 2^{m_2} 3^{m_3} \cdots),
\]
where only finitely many $m_i$ are nonzero. It is just a slight abuse of this notation to allow infinitely many nonzero multiplicities, and we will identify these more general multisets $\{1^{m_1} 2^{m_2} \dots i^{m_i} \dots\}$ with infinite multisets of positive integers (or subsets of $\mathbb{N}$ if all $m_i$ equal $0$ or $1$). If we also allow $m_i$ to take negative values, then we will assume a part $i$ with negative multiplicity belongs to a ``reciprocal'' partition, e.g.
\[
\lambda^{-1} = (1^{-m_1} 2^{-m_2} 3^{-m_3} \cdots),
\]
or as a component of a ``formal multipartition'' of the shape $\gamma\lambda^{-1}$. This is the part-multiplicity notation for overpartitions in \cite{Sch-over}, where a negative multiplicity marks an overlined part.

We wish to abstract the structures of partitions' multiplicities. Let us define a multiplicity operator $(m_1, m_2, m_3, \dots)$ from the sequence of multiplicities associated to partition $\lambda$ or another multiset of positive integers (allowing infinitely or finitely many nonzero $m_i \in \mathbb{Z}$), the entries of which we let act by ``exponentiation'' on the positive integers as follows:
\[
\mathbb{N}^{(m_1, m_2, m_3, \dots)} = \{1, 2, 3, \dots\}^{(m_1, m_2, m_3, \dots)} := \{1^{m_1} 2^{m_2} 3^{m_3} \cdots\}.
\]
If there are only finitely many nonzero $m_i$ the object is a (formal) partition, and we write
\[
\mathbb{N}^{(m_1, m_2, m_3, \dots)} = (1^{m_1} 2^{m_2} 3^{m_3} \cdots) = \lambda.
\]
Thus the multiplicity operators (central players in Andrews's theory of partition ideals \cite[Ch.~8]{Andrews}) are analogous to logarithms in this setting. It is natural then to define
\[
\log_{\mathbb{N}} \lambda := (m_1, m_2, m_3, \dots),
\]
with $\log_{\mathbb{N}} \emptyset = (0, 0, 0, \dots)$. Direct computation of partition products and quotients shows multiplicity operators enjoy addition ``$\oplus$'', subtraction ``$\ominus$'' and multiplication by a positive integral constant:
\begin{align*}
(m_1, m_2, m_3, \dots) \oplus (n_1, n_2, n_3, \dots) &:= (m_1 + n_1, m_2 + n_2, m_3 + n_3, \dots),\\
(m_1, m_2, m_3, \dots) \ominus (n_1, n_2, n_3, \dots) &:= (m_1 - n_1, m_2 - n_2, m_3 - n_3, \dots),\\
k \cdot (m_1, m_2, m_3, \dots) &:= (k \cdot m_1, k \cdot m_2, k \cdot m_3, \dots),
\end{align*}
much as with standard exponents (thus $(0, 0, 0, \dots)$ is the additive identity), such that
\[
\log_{\mathbb{N}}(\lambda\gamma) = \log_{\mathbb{N}} \lambda \oplus \log_{\mathbb{N}} \gamma, \qquad \log_{\mathbb{N}}(\lambda/\gamma) = \log_{\mathbb{N}} \lambda \ominus \log_{\mathbb{N}} \gamma,
\]
\[
\log_{\mathbb{N}}(\lambda^k) = k \log_{\mathbb{N}} \lambda.
\]

We can allow the multiplicity operator to act on a multiset of positive integers as well by turning each of the $m_i$ occurrences of $i$ in the initial multiset into $n_i$ copies of itself in the resulting multiset. Then by noting the effect of applying two multiplicity operators to the set $\mathbb{N}$ one after the other, we can also define multiplication ``$\otimes$'' by the operation
\[
(m_1, m_2, m_3, \dots) \otimes (n_1, n_2, n_3, \dots) := (m_1 n_1, m_2 n_2, m_3 n_3, \dots).
\]
Endowed with the $\oplus$ and $\otimes$ operations, multiplicity operators form a semiring with identity $(1, 1, 1, \dots)$; if we also allow negative multiplicities, these operators form a ring. The identity $(1, 1, 1, \dots)$ is $\log_{\mathbb{N}}$ of the infinite multiset $\mathbb{N}$ itself, and the ring has zero divisors, e.g.\ $(1, 0, 0, \dots) \otimes (0, 1, 0, \dots) = (0, 0, 0, \dots)$.\footnote{This multiplicity Hadamard product $\otimes$ also acts on partitions: one can write  $\lambda \otimes \gamma$ as a shorthand to denote $(m_1, m_2, m_3, \dots) \otimes (n_1, n_2, n_3, \dots)$; then $m_i(\lambda \otimes \gamma) = m_i(\lambda)\, m_i(\gamma)$.}

\section{Partitions induce other multisets and bijections}\label{sec:induce}

Likewise, one may abstract the multiplicity sequence $(m_1, m_2, m_3, \dots)$ from a partition $\lambda$ and apply it to an ordered set $S = \{s_1, s_2, s_3, \dots\}$ to induce a multiset in $M(S)$ indexed by $\lambda$:
\[
S^{(\log_{\mathbb{N}} \lambda)} = S^{((m_1, m_2, m_3, \dots))} = \{s_1^{m_1} s_2^{m_2} s_3^{m_3} \cdots\},
\]
where we use additional parentheses in the exponent when $S \neq \mathbb{N}$ to distinguish cases where the multiplicities act on the indices (and, conversely, every finite ordered multiset is associated to a partition by abstracting the multiplicities in order). For instance, with $\mathbb{P} = \{p_1, p_2, p_3, \dots\}$ the primes in order, we have
\[
\sum_{\lambda \in \cP} \mathbb{P}^{(\log_{\mathbb{N}} \lambda)} = \sum_{\lambda \in \cP} \big(2^{m_1(\lambda)}\, 3^{m_2(\lambda)}\, 5^{m_3(\lambda)} \cdots p_i^{m_i(\lambda)} \cdots\big) = \cP_{\mathbb{P}},
\]
producing a bijective map, say $\pi : \cP \to \cP_{\mathbb{P}}$, between $\cP$ and the set $\cP_{\mathbb{P}} \subset \cP$ of ``prime partitions'' whose parts are all prime numbers, which is studied in \cite{DJS, KR}. As the prime factorizations of positive integers are in bijective correspondence with prime partitions (see \cite{AE}), then if we set $m = N(\pi(\lambda))$, $n = N(\pi(\gamma))$, where $N$ is the partition norm (product of parts), we recover integer arithmetic from this multipartition algebra, viz.
\[
N(\pi(\lambda + \gamma)) = m + n, \qquad N(\pi(\lambda\gamma)) = mn.
\]
Here $N \circ \pi$ is the supernorm $\Nhat(\lambda) = p_{\lambda_1} p_{\lambda_2} \cdots p_{\lambda_r}$ of \cite{DJS} (see also \cite{Lag}), which is completely multiplicative; so it extends to a ring homomorphism from finite multipartitions onto $\mathbb{Z}$, sending each $(n)$ to $p_n$. It is not injective on multipartitions, e.g.\ $(1, 1) - 2(1) \mapsto 4 - 2 \cdot 2 = 0$, so integer arithmetic is recovered as a quotient of this algebra. More explicitly, the supernorm map together with the  mapping $x_n \mapsto q^n$ give, respectively,
\[
R/(x_n - p_n : n \geq 1) \cong \mathbb{Z}, \qquad R/(x_n - x_1^n : n \geq 2) \cong \mathbb{Z}[q];
\]
in each case the kernel is the  ideal in the denominator of the quotient,   and the map is surjective.

Furthermore, well-known bijections between subsets of $\cP$ reveal rather obscure bijections between subsets of $\mathbb{N}$. For instance, as is studied in \cite{DJS}, there is a natural one-to-one correspondence between positive integers with $k$ prime factors including repetition, and positive integers whose largest prime factor is $p_k$ (the $k$th prime), by the correspondence between partitions of length $k$ and partitions with largest part $k$. Similarly, there is a natural bijection between the squarefree integers and integers having only odd-indexed prime factors (i.e., divisible only by $p_1 = 2$, $p_3 = 5$, $p_5 = 11$, etc.), by the correspondence between partitions into distinct parts and partitions into odd parts.  

It is the author's hope that new partition bijections, congruences and interrelations can be identified by applying the isomorphism theorems and other tools from abstract algebra. For the ring of overpartitions, a first step in this direction is already taken in \cite{Sch-over}.   

\section{Examples of applications}\label{sec:examples}

Here are some ``textbook examples'' of applications of this algebra; the results are mostly classical and can be proved by other methods.\footnote{These realize, in part, the goal stated at the close of \cite[Appendix~B]{Sch-thesis}.} Both examples act on multiplicities, in the sense of Section~3: the first rewrites them in base $d$, the second multiplies them by a prime $t$. In the second, the argument takes place on the partitions themselves: the rotation that proves the Frobenius congruence in this ring acts on partitions through their $t$-quotients (Theorem~\ref{thm:frobcong}). We begin by applying the First Isomorphism Theorem, along the lines of the proofs in \cite{Sch-over}.

Recall that $R = \mathbb{Z}[x_1, x_2, x_3, \dots]$ is the ring of finite multipartitions with negatives, where $x_n = (n)$. For an integer $d \geq 2$, let $R_d \subseteq R$ denote the subring of multipartitions whose component partitions have no part divisible by $d$, and let $I_d$ denote the ideal of $R$ generated by the multipartitions
\[
(n)^d - (dn), \qquad n \geq 1,
\]
noting that $(n)^d$ is the partition with $d$ parts equal to $n$.

\begin{theorem}\label{ex:glaisher}
The quotient ring $R/I_d$ is isomorphic to the ring $R_d$.
\end{theorem}

\begin{proof}
Every positive integer can be written uniquely as $n = d^k m$ with $k \geq 0$ and $d \nmid m$. Let us define a map $\psi_d : R \to R_d$ on partitions of length one by
\[
\psi_d\big((d^k m)\big) := (m)^{d^k},
\]
and extend it to $R$ multiplicatively and linearly. Then $\psi_d$ is a homomorphism of rings; it preserves the size of each partition, since $|(m)^{d^k}| = d^k m$; and its image is $R_d$, since $\psi_d$ fixes every partition having no part divisible by $d$. The kernel of $\psi_d$ contains $I_d$, as $\psi_d\big((n)^d\big) = \psi_d\big((dn)\big)$ for all $n \geq 1$. Conversely, by induction on $k$, $(d^k m)$ is congruent to $(m)^{d^k}$ modulo $I_d$, thus every $A \in R$ is congruent to $\psi_d(A)$ modulo $I_d$; so if $\psi_d(A) = O$ then $A \in I_d$, and the kernel is exactly $I_d$. Then the theorem follows from the First Isomorphism Theorem.
\end{proof}

Theorem~\ref{ex:glaisher} has a well-known classical consequence.

\begin{corollary}[Glaisher \cite{Glaisher}]\label{cor:glaisher}
The isomorphism of Theorem~\ref{ex:glaisher} induces a size-preserving bijection between   partitions with no part repeated $d$ or more times and partitions with no part divisible by $d$; the two sets of partitions of $n$ are equinumerous.
\end{corollary}

\begin{proof}
Note that replacing $d$ parts equal to $n$ by one part $dn$ lowers the number of parts, so every partition is congruent modulo $I_d$ to a partition with no part repeated $d$ or more times. If $\lambda$ is such a partition, with $c_k < d$ parts equal to $d^k m$ for each $k \geq 0$, then $m$ has multiplicity $\sum_{k \geq 0} c_k d^k$ in $\psi_d(\lambda)$. By the uniqueness of base-$d$ expansions, $\psi_d$ maps the partitions with no part repeated $d$ or more times bijectively onto the partitions with no part divisible by $d$, preserving size.
\end{proof}

The map on partitions is Glaisher's bijection, and the case $d = 2$ is Euler's theorem that partitions of $n$ into distinct parts are equinumerous with partitions of $n$ into odd parts, noted at the end of the previous section; by way of the supernorm, $\psi_2$ is the completely multiplicative map on $\mathbb{N}$ sending $p_{2^k m}$ to $p_m^{2^k}$ for $m$ odd, e.g.\ $6 \mapsto 8$ and $30 \mapsto 40$, which restricts to the bijection there between squarefree integers and integers with only odd-indexed prime factors.

The next family of examples concerns partition congruences. For   $t\in \mathbb P$, let $F(\lambda) := \lambda^t$ be the partition whose multiplicities are those of $\lambda$ multiplied by $t$, so that $\log_{\mathbb{N}} F(\lambda) = t\log_{\mathbb{N}}\lambda$; then $F\bigl(\sum_\lambda c_\lambda \lambda\bigr) := \sum_\lambda c_\lambda \lambda^t$ is a ring endomorphism of multipartitions. The next lemma is the Frobenius congruence in this setting.

\begin{lemma}\label{lem:frob}
For every prime $t$ and every multipartition $A$ with integer coefficients, $A^t \equiv F(A) \pmod{t}$.
\end{lemma}

\begin{proof}
Write $A = \sum_\lambda c_\lambda \lambda$. The coefficient of $\nu$ in $A^t$ is the sum of $c_{\lambda_1} \cdots c_{\lambda_t}$ over the $t$-tuples $(\lambda_1, \dots, \lambda_t)$ with $\lambda_1 \cdots \lambda_t = \nu$. The cyclic group of order $t$ rotates these tuples, preserving the product and the term. A tuple that is not constant lies in an orbit of exactly $t$ tuples, since $t$ is prime, so such orbits contribute multiples of $t$; the constant tuple $(\lambda, \dots, \lambda)$ contributes $c_\lambda^t \equiv c_\lambda \pmod{t}$ to $\nu = F(\lambda)$.
\end{proof}

Under the size map $\lambda \mapsto q^{|\lambda|}$ the lemma becomes the classical congruence $f(q)^t \equiv f(q^t) \pmod{t}$; applied to the empty Pochhammer symbol it gives $\poch_\infty^t \equiv \prod_{n \geq 1} (\emptyset - (n)^t) \pmod{t}$.

To bring the lemma to bear on $p(n)$, the number of partitions of $n$, we use Littlewood's decomposition (see \cite{JK}). A partition is a $t$-core if none of its hook lengths is divisible by $t$. Each partition $\lambda$ determines a $t$-core $\mathrm{core}(\lambda)$ and a $t$-tuple of partitions $\mathrm{quot}(\lambda) = (\lambda^{(0)}, \dots, \lambda^{(t-1)})$, its $t$-quotient, and $\lambda \mapsto (\mathrm{core}(\lambda), \mathrm{quot}(\lambda))$ is a bijection onto all such pairs, with $|\lambda| = |\mathrm{core}(\lambda)| + t \sum_r |\lambda^{(r)}|$. Explicitly (see \cite[Ch.~2]{JK} and \cite[\S 2]{GKS}), choose a multiple $b$ of $t$ at least the number of parts of $\lambda$, place beads at the positions $\lambda_i - i + b$ for $1 \leq i \leq b$, where $\lambda_i := 0$ beyond the last part of $\lambda$, and arrange the positions on $t$ runners by their residues modulo $t$, so that position $t k + r$ lies on runner $r$ at level $k$. Sliding a bead up one level into an empty position removes a rim hook of length $t$ from $\lambda$, and sliding every bead as far up its runner as it will go gives the beads of $\mathrm{core}(\lambda)$. If the beads on runner $r$ lie at levels $k_1 > k_2 > \dots > k_s$, then $\lambda^{(r)}$ is the partition with parts $k_j - (s - j)$, the numbers of empty positions above the beads. This labelling of the quotient does not depend on the choice of $b$. Let $a_t(m)$ be the number of $t$-cores of $m$, with $a_t(m) = 0$ for $m < 0$. (The decomposition holds for every integer $t \geq 2$, prime or not.)

The examples that follow build on the methods of Garvan, Kim and Stanton, who let the symmetric group $S_t$ act on partitions by permuting the $t$-quotient \cite[\S 6]{GKS}; rotating the quotient is the action of a $t$-cycle in $S_t$.

\begin{theorem}\label{thm:frobcong}
For every prime $t$ and every $n \geq 0$,
\[
p(n) \equiv \sum_{j \geq 0} a_t(n - t^2 j)\, p(j) \pmod{t}.
\]
Consequently, for each residue $0 \leq r < t$, $p(t n + r) \equiv 0 \pmod{t}$ for all $n \geq 0$ if and only if $a_t(t m + r) \equiv 0 \pmod{t}$ for all $m \geq 0$.
\end{theorem}

\begin{proof}
Rotating the quotient, which sends $\lambda$ to the partition with the same $t$-core and quotient $(\lambda^{(t-1)}, \lambda^{(0)}, \dots, \lambda^{(t-2)})$, is a size-preserving action of the cyclic group of order $t$ on the partitions of $n$: the rotation in the proof of Lemma~\ref{lem:frob}, carried to partitions through their quotients. Its orbits have $1$ or $t$ elements, so $p(n)$ is congruent modulo $t$ to the number of fixed points. A partition is fixed exactly when its quotient is constant, $(\mu, \dots, \mu)$, and then $|\lambda| = |\mathrm{core}(\lambda)| + t^2 |\mu|$; there are $\sum_j a_t(n - t^2 j)\, p(j)$ such partitions. For the second statement, if $n \equiv r \pmod{t}$ then every argument $n - t^2 j$ is also $\equiv r$. So the core congruences give $p(n) \equiv 0$; conversely, if $p(t n + r) \equiv 0$ for all $n$, then $a_t(n) \equiv -\sum_{j \geq 1} a_t(n - t^2 j)\, p(j)$ for $n \equiv r$, and induction on $n$ gives $a_t(n) \equiv 0$.  
\end{proof}

Equivalently, Lemma~\ref{lem:frob} applied to $\poch_\infty$ gives $(q^t; q^t)_\infty^t \equiv (q^{t^2}; q^{t^2})_\infty \pmod{t}$ under the map $\lambda \mapsto q^{t |\lambda|}$, and Littlewood's decomposition gives $\sum_{n \geq 0} p(n)\, q^n = (q^t; q^t)_\infty^{-t} \sum_{m \geq 0} a_t(m)\, q^m$; together these yield the same congruence. For $t = 2$ the $2$-cores are the staircase partitions $(k, k-1, \dots, 2, 1)$, so $a_2(m) = 1$ if $m$ is a triangular number and $a_2(m) = 0$ otherwise, and the theorem gives MacMahon's recurrence for the parity of $p(n)$ \cite{MacMahon}.

\begin{corollary}\label{cor:cores}
For every prime $t$,
\[
\sum_{n \geq 0} p(n)\, q^n \equiv \prod_{i \geq 0} A_t\bigl(q^{t^{2i}}\bigr) \pmod{t}, \qquad A_t(q) := \sum_{m \geq 0} a_t(m)\, q^m;
\]
that is, $p(n)$ modulo $t$ is determined by the numbers of $t$-cores alone.
\end{corollary}

\begin{proof}
Theorem~\ref{thm:frobcong} says $\sum_n p(n) q^n \equiv A_t(q) \sum_j p(j) q^{t^2 j} \pmod{t}$; then applying this congruence recursively on the right-hand side proves the corollary.
\end{proof}

  Theorem~\ref{thm:frobcong} also has a well-known consequence: the Ramanujan congruences.

\begin{corollary}[Ramanujan] For $n\geq 0$, we have that
\begin{flalign*} p(5n+4) &\equiv 0 \pmod{5},\\ p(7n+5) &\equiv 0 \pmod{7},\\ p(11n+6) &\equiv 0 \pmod{11}.
\end{flalign*}
\end{corollary}

\begin{proof}
Garvan, Kim and Stanton \cite{GKS} construct fixed-point-free actions of the cyclic groups of orders $5$, $7$ and $11$ on the $5$-cores of each size $5m+4$, the $7$-cores of each size $7m+5$ and the $11$-cores of each size $11m+6$, from symmetries of quadratic forms on core vectors. Hence $a_5(5m+4) \equiv 0 \pmod{5}$, $a_7(7m+5) \equiv 0 \pmod{7}$ and $a_{11}(11m+6) \equiv 0 \pmod{11}$, and Theorem~\ref{thm:frobcong} applies.  
\end{proof}

\begin{remark}
The same methods can extend congruences of the preceding types to prime-power moduli, such as the modulus $25$ \cite[\S 6]{GKS}. It seems likely that these methods extend in some form to arbitrary moduli, as in e.g.\ \cite{Ahlgren, Ono}.
\end{remark}

We observe that the ring $R = \mathbb{Z}[x_1, x_2, x_3, \dots]$ of finite multipartitions is isomorphic as a graded ring to the ring $\Lambda$ of symmetric functions \cite{Macdonald}, via $x_n \mapsto h_n$, the complete homogeneous symmetric functions. It is the author's hope that  classical algebraic theorems and  methods can be brought to bear on the theory of partitions in full force.
 
\section*{Methods}

Sections 1--4 present the author's theoretical framework, conceived and developed in \cite[Appendix~B]{Sch-thesis} and \cite{Sch-notes}. The ``textbook'' examples in Section~\ref{sec:examples} were developed with the assistance of artificial intelligence (AI) systems Claude Opus 5.5 (Anthropic) and ChatGPT Astra 6.2 (OpenAI), working to the author's exact specifications: using specified algebraic methods, the AI agents proposed the constructions and drafted the proofs of Theorems~\ref{ex:glaisher} and~\ref{thm:frobcong} and  their corollaries and wrote the  details of Littlewood's decomposition, made  numerical checks, verified  references, and assisted with checking the   paper for errors. The author wrote the theoretical framework,  planned the program of applications, posed the ``textbook'' examples as problems, personally verified all mathematics and revised any AI text by hand, and takes full responsibility for the paper and its content. The author regards transcripts of conversations with AI agents as computational data, like code and its output, which can be checked and cited; the author will share the Python code and the AI chat transcripts on request.


\section*{Acknowledgments}
This study was    influenced  by conversations with Krishnaswami Alladi, George E. Andrews, Olivia Beckwith, Philip Cuthbertson, Madeline L. Dawsey, Philip Engel, Michael Griffin, David Hemmer, Maurice Hendon, Marie Jameson, Matthew Just, William Keith, Jeffrey Lagarias, Ken Ono, Raman Parimala, Larry Rolen,  Maxwell Schneider, Andrew V. Sills, Ian Wagner and Hunter Waldron; and by Don Zagier's study \cite{Zagier} of the $q$-bracket of Bloch and Okounkov. Thank you to David Hemmer for noting corrections to a previous draft.

\end{document}